\documentclass[a4paper, 11pt]{article}

\usepackage{multirow,array}
\usepackage[american]{babel}
\usepackage{amsmath, amsthm, amssymb, amsfonts}
\usepackage[round]{natbib}
\usepackage{graphicx}
\usepackage[hang, small, bf]{caption}
\usepackage{color}
\usepackage[usenames,dvipsnames,svgnames,table]{xcolor}
\usepackage[colorlinks=true,
            linkcolor=blue,
            urlcolor=blue,
            citecolor=blue]{hyperref}
\usepackage{hyperref}
\usepackage[utf8]{inputenc}                                    
\usepackage[T1]{fontenc}
\usepackage[all,cmtip]{xy}
\usepackage{yfonts}

\newtheorem{pro*}{Proposition}[section]

\newtheorem{thm*}[pro*]{Theorem}

\newtheorem{rq*}[pro*]{Remark}

\newtheorem{def*}[pro*]{Definition}

\newtheorem{lem*}[pro*]{Lemma}

\newtheorem{not*}[pro*]{Notations}

\newtheorem{con*}[pro*]{Corollary}

\newtheorem{ex*}[pro*]{Example} 

\numberwithin{equation}{section}

\usepackage{lmodern}
\usepackage{newpxtext,newpxmath}

\begin{document}

\title {Correction to: Asymptotic value in frequency-dependent games with separable payoffs: a differential approach} 
\author{Joseph M. Abdou\textsuperscript{1} \and Nikolaos Pnevmatikos\textsuperscript{2,*}}
\maketitle
{\renewcommand{\thefootnote}{}
\footnotetext{\textsuperscript{1}Centre d'Économie de la Sorbonne, Université Paris 1
  Panthéon-Sorbonne, 106-112 Boulevard de l'Hôpital, 75647 Paris Cedex 13, France.
  Email: \texttt{abdou@univ-paris1.fr}}
\footnotetext{\textsuperscript{2}Université Paris-Panthéon-Assas, LEMMA and iLW,
  4 Rue Blaise Desgoffe, 75006 Paris, France.
  Email: \texttt{nikolaos.pnevmatikos@assas-universite.fr}}
\footnotetext{\textsuperscript{*}Corresponding author.}}
\maketitle

\begin{abstract}
We correct an error concerning the discounted evaluation in \cite{abdou2019asymptotic}. The discounted value was incorrectly identified with that of a discretized differential game. A counterexample shows that the average and discounted limits may differ. The results for the average evaluation remain valid.

 \end{abstract}

\

\rm

\


\

\textbf{Introduction}. This note corrects an error concerning the discounted evaluation in \cite{abdou2019asymptotic}. In the geometric discretization of the associated differential game, rescaling the remaining time interval requires a simultaneous rescaling of the state. This state rescaling was omitted, leading to an incorrect identification of the discretized and discounted values. We derive the corrected recursion and construct a counterexample in which the average and discounted limits both exist but differ. The results for the average evaluation remain valid, whereas the original argument does not establish the existence of the discounted limit in general. A separate paper by \cite{pnevmatikos2026revisiting} establishes the existence of both limits for the whole class of games with separable payoffs and provides explicit integral representations through a direct argument. The counterexample below is treated independently here.

Section \ref{Section 1} recalls the model. Section \ref{Section corrigendum} explains the error, derives the corrected recursion, and presents the counterexample.

\

\section{Model and notation}\label{Section 1}

We recall the model of \cite{abdou2019asymptotic}. Let $I,J$ be finite action sets, let $A,H\in\mathbb{R}^{I\times J}$, and set $\mathcal Z:=\mathbb{N}^{I\times J}$, with $\mathbb{N}=\{0,1,\ldots\}$. Starting from $z_0=z\in\mathcal Z$, the players observe past actions and choose $i_t\in I$ and $j_t\in J$ simultaneously at each stage $t\geq1$. The state and Player $1$'s payoff are
\[
z_t=z_{t-1}+e_{i_tj_t},
\qquad
g_t=a_{i_tj_t}+h(z_{t-1}),
\]
where $(e_{ij})$ is the canonical basis and
\begin{equation}
h(q):=
\begin{cases}
\langle H,q\rangle/|q|, & q\neq\mathbf0,\\
0, & q=\mathbf0,
\end{cases}
\qquad q\in\mathcal Q:=\mathbb{R}_+^{I\times J}.
\end{equation}
Here $|\cdot|$ is the $\ell^1$-norm and
$\langle\cdot,\cdot\rangle$ is the canonical inner product.
Player $2$ receives the opposite payoff. Given $N \in \mathbb{N}^*$ and $\lambda \in (0,1)$, for behavioral strategies $\sigma,\tau$, define
\[
\gamma_N(z,\sigma,\tau)
:=\mathbb E^z_{\sigma,\tau}
\left[\frac1N\sum_{t=1}^N g_t\right],
\qquad
\gamma_\lambda(z,\sigma,\tau)
:=\mathbb E^z_{\sigma,\tau}
\left[\sum_{t=1}^{\infty}\lambda(1-\lambda)^{t-1}g_t\right].
\]
We denote the corresponding values by $\mathbf V_N(z)$ and $\mathbf V_\lambda(z)$. Their existence follows from backward induction and the discounted Shapley contraction argument, respectively, see \cite{mertens2015repeated}. By Proposition~3.2 of \citet{abdou2019asymptotic}, convergence of $\mathbf{V}_N(z)$ as $N\to\infty$, or of $\mathbf{V}_\lambda(z)$ as $\lambda\to0$, at one initial state implies convergence at every initial state, with the same
limit for the corresponding evaluation.\\
Write $\Delta(I)$ and $\Delta(J)$ for the mixed-action simplices, and $(u\otimes v)_{ij}:=u_iv_j$. For $\lambda\in(0,1)$, set
\begin{align}\label{defPsilambda}
\mathcal Q_\lambda:=\lambda\mathcal Z\,\,\,\,\,\,\,\text{and}\,\,\,\,\,\, \Psi_\lambda(q):=\mathbf V_\lambda(q/\lambda).
\end{align}
Since $h(q/\lambda)=h(q)$, the discounted Shapley equation gives,
for every $q\in\mathcal Q_\lambda$,
\begin{equation}
\Psi_\lambda(q)
=\lambda h(q)
+\max_{u\in\Delta(I)}\min_{v\in\Delta(J)}
\sum_{i,j}u_iv_j
\left[
\lambda a_{ij}
+(1-\lambda)\Psi_\lambda(q+\lambda e_{ij})
\right].
\end{equation}
The next section compares this recursion with that of the geometrically discretized differential game used in \cite{abdou2019asymptotic}.

\

\

\section{Corrigendum to the discounted limit identification}\label{Section corrigendum}

In \cite{abdou2019asymptotic}, we claimed that, for every initial state $z\in\mathcal Z$, the finite-horizon values $\mathbf V_N(z)$ and the discounted values $\mathbf V_\lambda(z)$ converge to the same limit as $N\to\infty$ and $\lambda\to0$, respectively. The existence of this common limit is what we mean by the existence of an \emph{asymptotic value}. The counterexample below shows that these two limits do not coincide in general. \\
In this section, we first identify the error in the argument for the discounted game and derive the corrected recursion, and then give an explicit counterexample.

\noindent We use the notation of the earlier paper. Fix $\lambda\in(0,1)$, and let $\mathcal{P}_\lambda=(t_k)_{k\ge0}$ be the geometric partition of $[0,1)$, where $t_k=1-(1-\lambda)^k$, $t_{k+1}-t_k=\lambda(1-\lambda)^k$. Denote by $W_{\mathcal{P}_\lambda}(t,q)$ the value of the discretized differential game starting at time $t\in \mathcal{P}_\lambda$ and state $q\in \mathcal{Q}$. Writing $\pi_k:=t_{k+1}-t_k$, the discretized game has state dynamics $q_{k+1}=q_k+\pi_k u_k \otimes v_k$ and payoff of the $k$-th interval, $\pi_k\left(h(q_k)+\langle A, u_k \otimes v_k \rangle\right)$. Its total payoff is the sum of these interval payoffs over the remaining partition.
\\
The error occurs in the second equality of equation (2.21) in \cite{abdou2019asymptotic}, where the continuation value is rewritten using the identity
\[
W_{\mathcal{P}_\lambda}(\lambda,q')=(1-\lambda)W_{\mathcal{P}_\lambda}(0,q').
\]
This identity is not valid in general; rescaling the remaining time interval requires a simultaneous rescaling of the state. The correct identity is
\begin{align}\label{identityscale}
W_{\mathcal{P}_\lambda}(\lambda,q')=(1-\lambda)W_{\mathcal{P}_\lambda}\!\left(0,\frac{q'}{1-\lambda}\right).
\end{align}
To prove (\ref{identityscale}), put $\rho:=1-\lambda$. The intervals of the continuation game starting at time
$\lambda=t_1$ have lengths
\[
\pi_{r+1}=\lambda\rho^{r+1}=\rho\pi_r,
\qquad r\ge0.
\]
Fix a pair of continuation control sequences $(u_r,v_r)_{r\ge0}$. We index both games by the number of intervals elapsed since their respective starting times. Thus, $q_r$ denotes the state at time $t_{r+1}$ in the continuation game starting from $(\lambda,q')$, whereas $\widetilde{q}_r$ denotes the state at time $t_r$ in the game starting from $(0,q'/\rho)$, under the same controls. These times correspond under the rescaling
\[
\frac{t_{r+1}-\lambda}{\rho}=t_r.
\]
The two state sequences satisfy
\[
\,\,\,\,q_0=q', \qquad q_{r+1}=q_r+\pi_{r+1}u_r\otimes v_r,
\]
whereas
\[
\widetilde{q}_0=\frac{q'}{\rho}, \qquad \widetilde q_{r+1} =\widetilde{q}_r+\pi_r u_r\otimes v_r.
\]
Since $\pi_{r+1}=\rho\pi_r$, induction gives $q_r=\rho\widetilde{q}_r$ for every $r\ge0$. Using $h(\rho q)=h(q)$, including at $q=\mathbf{0}$, we therefore obtain
\begin{align*}
&\sum_{r=0}^{\infty} \pi_{r+1}\bigl(h(q_r)+\langle A,u_r\otimes v_r\rangle\bigr)=\rho\sum_{r=0}^{\infty}\pi_r\bigl(h(\widetilde q_r)+\langle A,u_r\otimes v_r\rangle\bigr).
\end{align*}
Both series converge absolutely, since the interval payoff rates are bounded and the interval lengths are summable.
\\
The correspondence between the two games preserves control histories and rescales state histories by the invertible map
$q\mapsto q/\rho$. It therefore induces a bijection between the admissible strategies of each player. Under corresponding
strategy pairs, the continuation payoff is $\rho$ times the payoff in the game starting from $(0,q'/\rho)$.
Taking the maximizing and minimizing operations, and using
$\rho>0$, yields
\[
W_{\mathcal{P}_\lambda}(\lambda,q')=\rho W_{\mathcal{P}_\lambda}\left(0,\frac{q'}{\rho}\right),
\]
as claimed.
\\
On the first interval $[0,\lambda)$, the payoff is $\lambda\bigl(h(q)+\langle A,u\otimes v\rangle\bigr)$,
and the next state is $q+\lambda u\otimes v$. The dynamic programming principle therefore gives
\[
W_{\mathcal P_\lambda}(0,q)=\lambda h(q)+\max_{u\in\Delta(I)}\min_{v\in\Delta(J)}\left\{\lambda\langle A,u\otimes v\rangle+W_{\mathcal P_\lambda}\bigl(\lambda,q+\lambda u\otimes v\bigr)\right\}.
\]
Applying the rescaling identity in (\ref{identityscale}) with $q'=q+\lambda u\otimes v$ yields
\begin{align}\label{correctrecursion}
W_{\mathcal{P}_\lambda}(0,q)={}&\lambda h(q)+\max_{u\in\Delta(I)}\min_{v\in\Delta(J)}
\Bigg\{\lambda\langle A,u\otimes v\rangle+(1-\lambda)W_{\mathcal{P}_\lambda}\!\left(0,\frac{q+\lambda u\otimes v}{1-\lambda}\right)\Bigg\}.
\end{align}
The assertion following equation (2.22) in \citet{abdou2019asymptotic}, that $W_{\mathcal P_\lambda}(0,\cdot)$ is the fixed point of the operator $\Theta_\lambda$ defined there, is therefore unjustified, and the counterexample below shows that it is false. Accordingly, the identity $\Psi_\lambda(\cdot)=W_{\mathcal P_\lambda}(0,\cdot)$ on $\mathcal Q_\lambda$ stated in Corollary~2.7 of that paper does not hold in general, and the discounted-limit identification in its Theorem~3.3 must be withdrawn. The conclusion concerning the average limit remains valid. Indeed, for the uniform partition $t_n=n/N$, the identification in Proposition 2.5 of \citet{abdou2019asymptotic} follows by backward induction over the nodes $t_n$. At each node, the affine representation on sets of states with the same total mass established in Proposition 2.4 of that paper makes the expected continuation under $u \otimes v$ equal to the continuation at the mean state. The recursion is written directly at each node $t_n$, with no rescaling of the remaining horizon, so the error described above does not arise. By contrast, the discounted limit does not coincide in general with the value of the associated finite-horizon differential game.

\

\noindent \textbf{Claim}. There exist separable frequency-dependent zero-sum repeated games for which, at every initial state $z\in\mathcal \mathcal{Z}$, the average and discounted values converge to distinct limits:
\[
\lim_{N\to\infty}\mathbf{V}_N(z)
\neq
\lim_{\lambda\to0}\mathbf{V}_\lambda(z).
\]
The example below, a one-player game with two actions, serves two purposes. First, it proves the Claim. Second, it shows exactly where the earlier argument breaks down. That argument identified $\Psi_\lambda$ with the value $W_{\mathcal{P}_\lambda}(0,\cdot)$ of the
discretized differential game and then relied on the convergence of the latter. We therefore compute, for the same game, both $\lim_{\lambda\to 0}\Psi_\lambda(\mathbf{0})$ and $\lim_{\lambda\to0}W_{\mathcal{P}_\lambda}(\mathbf 0)$, where
$W_{\mathcal{P}_\lambda}(\mathbf 0):=W_{\mathcal{P}_\lambda}(0,\mathbf 0)$.
We find
\[
\lim_{\lambda\to0}\Psi_\lambda(\mathbf 0)=1+r_*e^{-r_*}\simeq1.2815
\qquad\text{and}\qquad
\lim_{\lambda\to0}W_{\mathcal{P}_\lambda}(\mathbf 0)=1+\frac1e\simeq1.3679 .
\]
Here $r_*\in(0,1)$ is the constant characterized in Proposition \ref{prop:counterexample-discounted-limit}. The second limit also equals $\lim_{N\to\infty}\mathbf{V}_N(\mathbf{0})$, as explained in Corollary \ref{Finalresult} below using the average result of \cite{abdou2019asymptotic}. Hence, $\lim_{\lambda \to 0}\Psi_\lambda(\mathbf 0)<\lim_{\lambda \to 0} W_{\mathcal P_\lambda}(\mathbf{0})$.

\noindent \textbf{Counterexample}. Consider the one-player case in which $J$ is a singleton and
$I=\{i_1,i_2\}$ starting from the initial state $\mathbf{0}$. Let
\[
A=
\begin{bmatrix}
0\\
1
\end{bmatrix},
\qquad
H=
\begin{bmatrix}
1\\
0
\end{bmatrix}.
\]
Thus, writing $z=(z_1,z_2)$,
\[
h(z)=
\begin{cases}
\displaystyle \frac{z_1}{z_1+z_2}, & z\neq \mathbf{0},\\[0.2cm]
0, & z=\mathbf{0}.
\end{cases}
\]
Action $i_1$ has immediate payoff component $0$ and contributes to the numerator of the future frequency-dependent payoff, whereas action $i_2$ has immediate payoff component $1$. $\Gamma(z)$ denotes the one-player game starting at state $z\in \mathbb{N}^2$.

\medskip

\noindent\textbf{The original $\lambda$-discounted game}. Fix $\lambda\in(0,1)$ and put $\rho:=1-\lambda$. For every $m\geq 1$, define
\[
S_{\lambda,m}:=\sum_{n=m}^{\infty}\frac{\rho^n}{n}.
\]
We write $[x]_+:=\max\{x,0\}$.

\begin{lem*}\label{lem:counterexample-discounted-value}
The discounted value satisfies
\[
\Psi_\lambda(\mathbf{0})=\mathbf{V}_\lambda(\mathbf{0})=1+\lambda\sum_{m=1}^{\infty}\bigl[S_{\lambda,m}-\rho^{m-1}\bigr]_+.
\]
An optimal play chooses action $i_1$ at stage $m$ whenever $S_{\lambda,m}>\rho^{m-1}$ and action $i_2$ whenever
$S_{\lambda,m}<\rho^{m-1}$. Either action is optimal in case of equality.
\end{lem*}

\begin{proof}
For a fixed play, let $x_m\in\{0,1\}$ indicate whether action $i_1$ is chosen at stage $m$. The stage payoffs are $g_1=1-x_1$ and, for $k\geq 2$,
\[
g_k=1-x_k+\frac{1}{k-1}\sum_{m=1}^{k-1}x_m.
\]
Consequently, denoting by $\gamma_\lambda(\mathbf{0},x)$ the payoff of the deterministic play $x$ in the original $\lambda$-discounted game, we obtain
\begin{align*}
\gamma_\lambda(\mathbf{0},x)&=\sum_{k=1}^{\infty}\lambda\rho^{k-1}(1-x_k)+\sum_{k=2}^{\infty}\frac{\lambda\rho^{k-1}}{k-1}\sum_{m=1}^{k-1}x_m\\
&=1-\lambda\sum_{m=1}^{\infty}\rho^{m-1}x_m+\lambda\sum_{m=1}^{\infty}x_m\sum_{k=m+1}^{\infty}\frac{\rho^{k-1}}{k-1}\\
&=1+\lambda\sum_{m=1}^{\infty}x_m\bigl[S_{\lambda,m}-\rho^{m-1}\bigr].
\end{align*}
The interchange of sums is justified by nonnegativity. Moreover, Tonelli's theorem gives
\[
\lambda\sum_{m=1}^{\infty}S_{\lambda,m}=\lambda\sum_{n=1}^{\infty}\frac{\rho^n}{n}\sum_{m=1}^{n}1=\lambda\sum_{n=1}^{\infty}\rho^n=\rho.
\]
Thus, $\lambda \sum_{m \geq 1}\left|S_{\lambda,m}-\rho^{m-1}\right| \leq 1+\rho$, so the resulting payoff series is absolutely convergent, uniformly over all admissible plays. Maximizing separately over each $x_m\in\{0,1\}$ proves the formula and the stated optimality rule. Randomization cannot improve upon this payoff, since every realized play satisfies the same upper bound.
\end{proof}

\noindent Define the exponential integral
\[
E_1(s):=\int_s^\infty\frac{e^{-t}}{t}\,dt,\,\,\,\text{for}\,\,\, s>0,\,\,\,\,\,\,\text{and put}\,\,\,\,\,\,\,\,m_\lambda(s):=1+\left\lfloor\frac{s}{\lambda}\right\rfloor,\,\,\,\text{for}\,\,\, s\ge0.
\]

\

\noindent Define the step function $g_\lambda:[0,\infty)\to\mathbb R_+$ by
\[
g_\lambda(s):=[S_{\lambda,m}-\rho^{m-1}]_+,
\qquad s\in[(m-1)\lambda,m\lambda),\quad m\ge1.
\]

\begin{lem*}\label{lem:counterexample-discounted-coefficients}
For every $s>0$, as $\lambda \to 0$,
\[
S_{\lambda,m_\lambda(s)}\longrightarrow E_1(s)\,\,\,\,\,\,\text{and}\,\,\,\,\,\, \rho^{m_\lambda(s)-1}\longrightarrow e^{-s}.
\]
Consequently, for every $s>0$,
\[
g_{\lambda}(s) \longrightarrow \big[ E_1(s) - e^{-s}\big]_+,\,\,\,\,\,\,\text{as}\,\,\,\,\,\,\lambda \to 0.
\]
Moreover, for all $\lambda\in(0,1)$ and $s>0$,
\[
0\leq g_{\lambda}(s) \leq E_1(s)+e^{-s}
\qquad\text{and}\qquad \int_0^\infty\big(E_1(s)+e^{-s}\big)\,ds=2 .
\]
\end{lem*}

\begin{proof}
Put $a_\lambda:=-\ln\rho$. Since the function $x\mapsto e^{-a_\lambda x}/x$ is positive and decreasing,
integral comparison yields, for every $m\ge1$,
\begin{align}\label{integralcomparison1}
E_1(a_\lambda m)\leq S_{\lambda,m}\leq E_1(a_\lambda m)+\frac{\rho^m}{m}.
\end{align}
For fixed $s>0$, as $\lambda  \to 0$, we have $\lambda m_\lambda(s)\to s$, $m_\lambda(s)\to\infty$ and $a_{\lambda} / \lambda\to1$. \\
Hence, $a_\lambda m_\lambda(s)\to s$, and the preceding bounds imply $S_{\lambda,m_\lambda(s)}\to E_1(s)$. Similarly,
\[
\rho^{m_\lambda(s)-1}=\exp\bigl(-a_\lambda(m_\lambda(s)-1)\bigr)\longrightarrow e^{-s}\,\,\,\,\,\,\text{as}\,\,\,\,\lambda \to 0.
\]
Therefore, for every $s>0$, we have $g_{\lambda}(s) \to \big[ E_1(s) - e^{-s}\big]_+$ as $\lambda \to 0$. \\
For the bound, fix $\lambda\in(0,1)$, $s>0$, and write $m:=m_\lambda(s)$. Then, $\lambda m=\lambda+\lambda\lfloor s/\lambda\rfloor>s$ and $\lambda m\ge\lambda$. Moreover, $a_\lambda=-\ln(1-\lambda)\ge\lambda$. Since $E_1$ is decreasing and $a_\lambda m\ge\lambda m>s$,
\[
E_1(a_\lambda m)\le E_1(s)\,\,\,\,\,\,\,\,\text{and}\,\,\,\,\,\,\,\,\,
\frac{\rho^m}{m}=\frac{e^{-a_\lambda m}}{m}\le\frac{\lambda}{\lambda m}\,e^{-\lambda m}\le e^{-s}.
\]
The upper bound of the integral comparison in (\ref{integralcomparison1}) therefore gives
\[
0\le\big[S_{\lambda,m}-\rho^{m-1}\big]_+\le S_{\lambda,m}\le E_1(s)+e^{-s}.
\]
Finally, Tonelli's theorem yields
\[
\int_0^\infty E_1(s)\,ds=\int_0^\infty\frac{e^{-t}}{t}\left(\int_0^t ds\right)dt=\int_0^\infty e^{-t}\,dt=1.
\]
Therefore, since $\int_0^{\infty}e^{-s}ds=1$, the dominating function has integral $2$.
\end{proof}

\begin{pro*}\label{prop:counterexample-discounted-limit}
There exists a unique $r_*\in(0,1)$ such that $E_1(r_*)=e^{-r_*}$. Furthermore,
\[
\lim_{\lambda\to0}\Psi_\lambda(\mathbf{0})=1+r_*e^{-r_*}\simeq 1.281493630,
\]
where $r_*\simeq0.4348182044$.
\end{pro*}

\begin{proof}
On each interval $[(m-1)\lambda,m\lambda)$, $m_\lambda(s)=m$ and thus $g_{\lambda}$ is constant over this interval.
Its integral over this interval is therefore 
\[
\int_{(m-1)\lambda}^{m \lambda}g_{\lambda}(s)ds=\lambda \bigl[S_{\lambda,m}-\rho^{m-1}\bigr]_+.
\]
Since these intervals partition $[0,+\infty)$, countable additivity of the integral and Lemma~\ref{lem:counterexample-discounted-value} imply
\begin{align*}
\Psi_\lambda(\mathbf{0})&=1+\lambda \sum\limits_{m=1}^{\infty}\bigl[S_{\lambda,m}-\rho^{m-1}\bigr]_+ \\
&=1+\sum\limits_{m=1}^{\infty}\int_{(m-1)\lambda}^{m \lambda}\bigl[S_{\lambda,m_\lambda(s)}-\rho^{m_\lambda(s)-1}\bigr]_+ds\\
&=1+\int_0^\infty\bigl[S_{\lambda,m_\lambda(s)}-\rho^{m_\lambda(s)-1}\bigr]_+\,ds.
\end{align*}
By Lemma \ref{lem:counterexample-discounted-coefficients}, the integrands converge pointwise on $(0,+\infty)$ to $[E_1(s) - e^{-s}]_+$ and are dominated by the integrable function $E_1(s) + e^{-s}$. The dominated convergence theorem therefore yields
\[
\lim_{\lambda\to0}\Psi_\lambda(\mathbf{0})=1+\int_0^\infty [E_1(s)-e^{-s}]_+\,ds.
\]
To evaluate this integral, define $d(s):=E_1(s)-e^{-s}$. Its derivative is $d'(s)=e^{-s}\left(1-\frac1s\right)$. 
Thus $d$ is strictly decreasing on $(0,1)$ and strictly increasing on $(1,\infty)$. Moreover, $\lim_{s \to 0}d(s)=+\infty$, $d(1)<0$ and $\lim_{s\to\infty}d(s)=0$. These properties imply that $d$ vanishes at exactly one point $r_*\in(0,1)$, with
$d(s)>0$ for $0<s<r_*$ and $d(s)<0$ for $s>r_*$. Since
\[
\frac{d}{ds}\bigl(sE_1(s)\bigr)=E_1(s)-e^{-s}
\]
and $\lim_{s \to 0}sE_1(s)=0$, we obtain
\[
\int_0^\infty[E_1(s)-e^{-s}]_+\,ds=\int_0^{r_*}\bigl(E_1(s)-e^{-s}\bigr)\,ds=r_*E_1(r_*)=r_*e^{-r_*}.
\]
This proves the result.
\end{proof}

\medskip

\

\noindent \textbf{The discretized differential game}. Consider the same one-player example, starting from $q_0=\mathbf{0}$. Fix $\lambda\in(0,1)$, put $\rho:=1-\lambda$, and define $t_k^\lambda:=1-\rho^k$ and $\pi_k^\lambda:=t_{k+1}^\lambda-t_k^\lambda=\lambda\rho^k$, for $k\ge0$. For every $m\ge0$, set
\[
c_m^\lambda:=
\sum_{k=m+1}^{\infty}\frac{\pi_k^\lambda}{t_k^\lambda}.
\]

\begin{lem*}\label{lem:counterexample-discretized-value}
The value of the discretized differential game satisfies
\[
W_{\mathcal P_\lambda}(\mathbf{0})=1+\sum_{m=0}^{\infty}\pi_m^\lambda[c_m^\lambda-1]_+.
\]
An optimal control chooses action $i_1$ on the $m$-th interval whenever $c_m^\lambda>1$ and action $i_2$ whenever $c_m^\lambda<1$. Any mixture is optimal when $c_m^\lambda=1$.
\end{lem*}

\begin{proof}
Let $x_k\in[0,1]$ denote the weight assigned to action $i_1$ on $[t_k^\lambda,t_{k+1}^\lambda)$. The state dynamics are $q_{k+1}=q_k+\pi_k^\lambda(x_k,1-x_k)$. Writing $q_k=(q_{1,k},q_{2,k})$, the initial condition $q_0=\mathbf{0}$ gives
\[
q_{1,k}=\sum_{m=0}^{k-1}\pi_m^\lambda x_m\,\,\,\,\,\,\text{and}\,\,\,\,\,\, |q_k|=\sum_{m=0}^{k-1}\pi_m^\lambda=t_k^\lambda.
\]
Consequently, for $k\ge1$,
\[
h(q_k)=\frac{1}{t_k^\lambda}\sum_{m=0}^{k-1}\pi_m^\lambda x_m,
\]
whereas $h(q_0)=0$. Using $\sum_{k\ge0}\pi_k^\lambda=1$, the total payoff is
\begin{align*}
G_{\mathcal P_\lambda}(x)&=\sum_{k=0}^{\infty}\pi_k^\lambda\bigl(1-x_k+h(q_k)\bigr)\\
&=1-\sum_{m=0}^{\infty}\pi_m^\lambda x_m+\sum_{k=1}^{\infty}\frac{\pi_k^\lambda}{t_k^\lambda}\sum_{m=0}^{k-1}\pi_m^\lambda x_m\\
&=1+\sum_{m=0}^{\infty}\pi_m^\lambda x_m(c_m^\lambda-1).
\end{align*}
The interchange of sums is justified by nonnegativity. Moreover, Tonelli's theorem yields
\[
\sum_{m=0}^{\infty}\pi_m^\lambda c_m^\lambda=\sum_{k=1}^{\infty}\frac{\pi_k^\lambda}{t_k^\lambda}\sum_{m=0}^{k-1}\pi_m^\lambda=\sum_{k=1}^{\infty}\pi_k^\lambda=\rho.
\]
Thus, $\sum_{m\geq0}\pi_m^\lambda|c_m^\lambda-1|\leq1+\rho$, so the payoff series converges absolutely, uniformly over controls. Maximizing separately over each $x_m\in[0,1]$ proves the formula and the optimal policy.
\end{proof}

\

\noindent Define the step function $f_\lambda:[0,1)\to\mathbb R_+$ by 
\[ f_\lambda(t):=[c_m^\lambda-1]_+,\,\,\,\text{for}\,\,\,\, t\in[t_m^\lambda,t_{m+1}^\lambda),\,\,\, m\geq 0. \]

\begin{lem*}\label{lem:counterexample-discretized-coefficients}
For every $m\ge1$, $-\ln t_{m+1}^\lambda\leq c_m^\lambda \leq-\rho\ln t_m^\lambda$. Consequently, for every $t\in(0,1)$, 
\[
f_\lambda(t)\longrightarrow[-1-\ln t]_+\,\,\,\,\,\,\text{as}\,\,\,\,\,\,\lambda \to 0.
\] 
Furthermore, for every $\lambda\in(0,1)$ and $t\in(0,1)$, $0\le f_\lambda(t)\le1-\ln t$.
\end{lem*}

\begin{proof}
Since $s\mapsto1/s$ is decreasing, for every $k\ge1$,
\[
\int_{t_k^\lambda}^{t_{k+1}^\lambda}\frac{ds}{s}\leq \frac{\pi_k^\lambda}{t_k^\lambda}.
\]
Summing over $k\ge m+1$ gives $-\ln t_{m+1}^\lambda\le c_m^\lambda$. For the upper bound, use
$\pi_k^\lambda=\rho\pi_{k-1}^\lambda$ to obtain, for $k\ge2$,
\[
\frac{\pi_k^\lambda}{t_k^\lambda}=\rho\frac{\pi_{k-1}^\lambda}{t_k^\lambda}\leq \rho\int_{t_{k-1}^\lambda}^{t_k^\lambda}\frac{ds}{s}.
\]
Summing over $k\ge m+1$, with $m\ge1$, yields $c_m^\lambda\le-\rho\ln t_m^\lambda$. Fix $t\in(0,1)$ and let $k_\lambda(t)$ be the unique index such that $t\in[t^{\lambda}_{k_{\lambda}(t)},t^{\lambda}_{k_{\lambda}(t)+1})$. Since $\sup_{k\ge0}\pi_k^\lambda=\lambda$, both endpoints of this interval converge to $t$ as $\lambda\to0$. Moreover, $k_{\lambda}(t)\ge1$ for all sufficiently small $\lambda$, since $t_1^{\lambda}=\lambda<t$. The preceding bounds and $\rho\to1$ therefore imply $c_{k_{\lambda}(t)}^\lambda\longrightarrow-\ln t$. Taking positive parts proves the asserted convergence. To establish domination, set $m:=k_{\lambda}(t)$ and first suppose $m\ge1$. Since $t_m^\lambda\ge\lambda$ and $\pi_m^\lambda\le\lambda$, we have $t<t_{m+1}^\lambda=t_m^\lambda+\pi_m^\lambda \leq 2t_m^\lambda$. Hence,
\[
0\le f_\lambda(t)\leq c_m^\lambda\leq-\ln t_m^\lambda\leq-\ln t+\ln2 \leq1-\ln t.
\]
On the first interval, that is for $m=0$, $0<t<\lambda$, observe that
\[
c_0^\lambda=\frac{\pi_1^\lambda}{t_1^\lambda}+c_1^\lambda=\rho+c_1^\lambda \leq\rho(1-\ln\lambda).
\]
Consequently, $0\le f_\lambda(t)\leq c_0^\lambda\leq\rho(1-\ln\lambda)\leq 1-\ln t$, which completes the proof.
\end{proof}

\

\begin{pro*}\label{prop:counterexample-discretized-limit}
The value of the discretized differential game satisfies
\[
\lim_{\lambda\to0}W_{\mathcal P_\lambda}(\mathbf{0})=1+\frac1e \simeq1.367879441.
\]
\end{pro*}

\begin{proof}
Each interval $[t_m^\lambda,t_{m+1}^\lambda)$ has length $\pi_m^\lambda$ and $f_{\lambda}$ is constant over this interval. Its integral over this interval is therefore 
\[
\int_{t_m^{\lambda}}^{t_{m+1}^{\lambda}}f_{\lambda}(t)dt =  \pi_m^\lambda \bigl[c_m^{\lambda}-1\bigr]_+.
\]
Since these intervals partition $[0,1)$, countable additivity of the integral and Lemma \ref{lem:counterexample-discretized-value} imply
\begin{align*}
W_{\mathcal P_\lambda}(\mathbf{0})&=1+\sum\limits_{m=0}^{\infty}\pi_m^{\lambda}\bigl[c_m^{\lambda}-1\bigr]_+\\
&=1+\sum\limits_{m=0}^{\infty}\int_{t_m^{\lambda}}^{t_{m+1}^{\lambda}}f_{\lambda}(t)dt                    \\
&=1+\int_0^1 f_\lambda(t)\,dt.
\end{align*}
By Lemma~\ref{lem:counterexample-discretized-coefficients}, $f_\lambda(t)\to[-1-\ln t]_+$ for every $t\in(0,1)$,
and $0\le f_\lambda(t)\le1-\ln t$. Notice that $\int_0^1(1-\ln t)\,dt=2$. Dominated convergence therefore yields
\[
\lim_{\lambda\to0}W_{\mathcal P_\lambda}(\mathbf{0})=1+\int_0^1[-1-\ln t]_+\,dt.
\]
Since $-1-\ln t>0$ precisely when $0<t<e^{-1}$, we get
\[
\int_0^1[-1-\ln t]_+\,dt=\int_0^{e^{-1}}(-1-\ln t)\,dt=\bigl[-t\ln t\bigr]_0^{e^{-1}}=\frac1e,
\]
where $\lim_{t \to 0}t\ln t=0$. 
\end{proof}

\

\begin{con*}\label{Finalresult}
For every initial state $z\in\mathcal Z$, the one-player game $\Gamma(z)$ constructed above has distinct discounted and
average limits:
\[
\lim_{\lambda\to0}\mathbf{V}_\lambda(z)=1+r_*e^{-r_*}<1+\frac{1}{e}=\lim_{N\to\infty}\mathbf{V}_N(z).
\]
Consequently, frequency-dependent games with separable payoffs do not, in general, admit an asymptotic value.
\end{con*}

\begin{proof}
By Proposition~\ref{prop:counterexample-discounted-limit}, $\lim_{\lambda\to0}\Psi_\lambda(\mathbf{0})=1+r_*e^{-r_*}$, where $r_*\in(0,1)$. The function $r\mapsto re^{-r}$ is strictly increasing on $(0,1)$, so $r_*e^{-r_*}<e^{-1}$. Proposition \ref{prop:counterexample-discretized-limit} and the definition of $\Psi_{\lambda}$ in (\ref{defPsilambda}) imply
\begin{align}\label{lastrelation}
\lim\limits_{\lambda \to 0}\mathbf{V}_{\lambda}(\mathbf{0})=\lim_{\lambda\to0}\Psi_\lambda(\mathbf{0})< \lim_{\lambda\to0}W_{\mathcal P_\lambda}(\mathbf{0}).
\end{align}
The average result of \cite{abdou2019asymptotic}, together with the approximation argument developed there from \cite{souganidis1999two}, gives
\[
\lim_{N\to\infty}\mathbf V_N(\mathbf0)=W(0,\mathbf0)=\lim_{\lambda\to0}W_{\mathcal P_\lambda}(0,\mathbf0)=1+\frac1e.
\]
Here $W(0,\mathbf0)$ is the value of the associated differential game starting at time zero and state $\mathbf0$. This identity and (\ref{lastrelation}) establish the strict inequality at $z=\mathbf0$. Proposition 3.2 of \cite{abdou2019asymptotic} then implies that each of these two limits is independent of the fixed initial state. This proves the corollary and the Claim.
\end{proof}

\

\

\bibliographystyle{plainnat}
\bibliography{biblio}

@book{mertens2015repeated,
  title={Repeated games},
  author={Mertens, Jean-Fran{\c{c}}ois and Sorin, Sylvain and Zamir, Shmuel},
  volume={55},
  year={2015},
  publisher={Cambridge University Press}
}

@unpublished{pnevmatikos2026revisiting,
  author = {Pnevmatikos, Nikolaos},
  title  = {Limit values and uniform optimality in
frequency-dependent games with separable payoffs},
  year   = {2026},
  note   = {Working paper}
}

@incollection{souganidis1999two,
  author    = {Souganidis, Panagiotis E.},
  title     = {Two-player, zero-sum differential games and viscosity solutions},
  booktitle = {Stochastic and Differential Games},
  pages     = {69--104},
  publisher = {Springer},
  year      = {1999}
}

@article{abdou2019asymptotic,
  author  = {Abdou, Joseph M. and Pnevmatikos, Nikolaos},
  title   = {Asymptotic value in frequency-dependent games with separable payoffs: a differential approach},
  journal = {Dynamic Games and Applications},
  volume  = {9},
  number  = {2},
  pages   = {295--313},
  year    = {2019},
  doi     = {10.1007/s13235-018-0278-2}
}

\end{document}